\documentclass[11pt]{amsart}
\usepackage[T1]{fontenc}
\usepackage[utf8]{inputenc}
\usepackage{lmodern}
\usepackage{amsmath,amssymb,amsthm}
\usepackage[margin=1.1in]{geometry}
\usepackage{booktabs}
\usepackage{enumitem}
\usepackage{microtype}
\usepackage{xcolor}
\usepackage[colorlinks=true,linkcolor=blue!50!black,citecolor=blue!50!black,urlcolor=blue!50!black]{hyperref}

\newtheorem{theorem}{Theorem}[section]
\newtheorem{proposition}[theorem]{Proposition}
\newtheorem{lemma}[theorem]{Lemma}
\newtheorem{corollary}[theorem]{Corollary}
\theoremstyle{definition}
\newtheorem{example}[theorem]{Example}

\newtheorem{remark}[theorem]{Remark}
\numberwithin{equation}{section}

\DeclareMathOperator{\per}{per}
\DeclareMathOperator{\haf}{haf}
\DeclareMathOperator{\supp}{supp}
\DeclareMathOperator{\Var}{Var}
\newcommand{\E}{\mathbb{E}}
\newcommand{\D}[2]{D(#1\,\Vert\,#2)}
\newcommand{\Hc}{H_{\mathrm c}}
\newcommand{\F}{F}
\newcommand{\Be}{\mathcal{B}}

\newcommand{\Rr}{\mathcal{R}}
\newcommand{\nG}[1]{\lVert #1\rVert_{\Gamma}}

\title[Random-order entropy bounds for permanents]{Random-order entropy bounds for permanents\\ and two conjectures of Gurvits and Samorodnitsky}
\author{The Nguyen}
\address{BitAlgo Research}
\email{thenguyen@bitalgoresearch.com}

\begin{document}

\begin{abstract}
The random-order entropy method bounds the permanent of a nonnegative matrix by a product of row factors $\Rr(a)$, each given by a concave maximization over the simplex. We compare this factor with two explicit functions of a row. First, we show that $\Rr(a)\le\sqrt2\prod_j(1-a_j)^{1-a_j}$ for every probability vector $a$. Hence every row-stochastic $n\times n$ matrix $A$ satisfies
\[
 \per A\le2^{n/2}\prod_{i,j}(1-a_{ij})^{1-a_{ij}},
\]
which was conjectured for doubly stochastic matrices by Gurvits (2011) and by Gurvits and Samorodnitsky (2014). We determine the equality cases. Second, we show that $\Rr(a)$ is at most the Orlicz norm in Samorodnitsky's extension of the Br\'egman--Minc inequality, recently proved by Sra; our argument uses Sra's scalar inequality but not his induction. So the random-order bound dominates both conjectured bounds, row by row. As a consequence, the constant $\sqrt2$ can be replaced by $\rho_k=\frac{(k!)^{1/k}}k\bigl(\frac k{k-1}\bigr)^{k-1}$ when all entries are at most $1/k$, and this is sharp for every $k\ge2$. We also prove that near-equality with constant $\sqrt2$ forces $A$ to consist, up to $o(n)$ rows, of nearly uniform $2\times2$ blocks, and we find the exact worst-case ratio, exponential in $n$, between the product above and the Bethe permanent.
\end{abstract}

\maketitle

\section{Introduction}\label{sec:intro}

Let $A=(a_{ij})$ be a nonnegative $n\times n$ matrix and $\per A=\sum_{\sigma}\prod_ia_{i,\sigma(i)}$ its permanent, that is, the total weight of the perfect matchings of a weighted bipartite graph. Two upper bounds for $\per A$ by a product over the rows were proposed by Gurvits and Samorodnitsky \cite{GS14}, partly in earlier work of each author. Both are meant to be sharp, and they come from different directions.

The first one is suggested by the Bethe approximation. Let
\begin{equation}\label{eq:F}
 \F(A)=\prod_{i,j}(1-a_{ij})^{1-a_{ij}},\qquad 0^0=1 .
\end{equation}
Building on Schrijver's inequality \cite{Schrijver}, Gurvits \cite{Gurvits11} proved that $\per A\ge\F(A)$ if $A$ is doubly stochastic. In the other direction, \cite{GS14} contains the bound $\per A\le2^n\F(A)$ for row-stochastic $A$ (nonnegative with unit row sums).

\begin{enumerate}[label=(C\arabic*),leftmargin=3em]
\item\label{C1} \emph{Every doubly stochastic $n\times n$ matrix satisfies $\per A\le2^{n/2}\F(A)$} (\cite[Conjecture 5.1(2)]{Gurvits11}, \cite[Conjecture 28]{ChertkovYedidia}, \cite[Conjecture 1.5]{GS14}).
\end{enumerate}

The second one is an extension of the Br\'egman--Minc inequality \cite{Bregman} from $0$--$1$ matrices to nonnegative matrices. Let
\begin{equation}\label{eq:phi}
 \varphi(x)=\Gamma(1+1/x)^{-x}\quad(0<x\le1),\qquad\varphi(0)=0,
\end{equation}
so that $\varphi(1/r)=(r!)^{-1/r}$. This function is increasing and concave \cite{Samorodnitsky08}, and for a nonzero vector $b\ge0$ we define $\nG b$ as the unique $R\ge\max_jb_j$ with $\sum_j\varphi^{-1}(b_j/R)=1$. This is an Orlicz norm, and it equals $c\,(r!)^{1/r}$ if $b$ has $r$ nonzero entries, all equal to $c$.

\begin{enumerate}[label=(C\arabic*),leftmargin=3em,resume]
\item\label{C2} \emph{Every nonnegative matrix with rows $a_1,\dots,a_n$ satisfies $\per A\le\prod_i\nG{a_i}$} (\cite[Conjecture 1.6]{Samorodnitsky08}, \cite[Conjecture 2.3]{GS14}).
\end{enumerate}

Sra \cite{Sra} has recently proved \ref{C2} by an induction based on H\"older's inequality and a new inequality on the simplex. The two bounds are not comparable, and no relation between them seems to have been known. In this paper we prove \ref{C1}, and we show that both bounds follow from a single one, which comes from the entropy method with a random ordering of the rows.

\subsection{The random-order row factor}

Logarithms are natural. For a probability vector $p$ on a finite set let $H(p)=-\sum_jp_j\log p_j$. For a uniformly random ordering $\pi$ of the coordinates, let $\pi_{\ge j}$ be the set consisting of $j$ and all coordinates after it. Define
\begin{equation}\label{eq:Lambda}
 \Lambda(p)=\sum_jp_j\,\E_\pi\log\frac{p(\pi_{\ge j})}{p_j},\qquad p(S)=\sum_{j\in S}p_j ,
\end{equation}
where terms with $p_j=0$ vanish, and for a nonzero vector $a\ge0$ define
\begin{equation}\label{eq:R}
 \log\Rr(a)=\max_p\Bigl\{\Lambda(p)+\sum_jp_j\log a_j\Bigr\},
\end{equation}
the maximum being over probability vectors $p$ supported in $\supp a$. Clearly $\Rr(ca)=c\,\Rr(a)$ for $c>0$. The following bound is implicit in the work of Anari and Rezaei \cite{AR}.

\begin{proposition}\label{prop:rowbound}
Every nonnegative $n\times n$ matrix with nonzero rows $a_1,\dots,a_n$ satisfies $\per A\le\prod_{i=1}^n\Rr(a_i)$. The functional $\Lambda$ is strictly concave on the simplex, so \eqref{eq:R} is a concave maximization problem with a unique solution.
\end{proposition}

\subsection{Main results}

Our first theorem compares $\Rr$ with the function in \ref{C1}.

\begin{theorem}\label{thm:row}
Every probability vector $a$ satisfies
\begin{equation}\label{eq:row}
 \Rr(a)\le\sqrt2\,\prod_j(1-a_j)^{1-a_j}.
\end{equation}
Equality holds if and only if $a$ has exactly two nonzero entries, both equal to $1/2$; in that case the maximum in \eqref{eq:R} is attained at $p=a$.
\end{theorem}

\begin{theorem}\label{thm:main}
Every row-stochastic $n\times n$ matrix $A$ satisfies
\begin{equation}\label{eq:main}
 \per A\le2^{n/2}\prod_{i,j}(1-a_{ij})^{1-a_{ij}} .
\end{equation}
Equality holds if and only if $n$ is even and, up to permutations of rows and columns, $A$ is a direct sum of $n/2$ copies of $\frac12J_2$, where $J_2$ is the $2\times2$ all-ones matrix.
\end{theorem}

This proves \ref{C1}, for the larger class of row-stochastic matrices. Written out, \eqref{eq:row} is an inequality between two arbitrary probability vectors $p$ and $a$, see \eqref{eq:two-vector}. For $p=a$ it reduces to the inequality of Anari and Rezaei \cite[Lemma 10]{AR}. The independence of $p$ and $a$ is essential here, because $p$ is a row of an unknown matrix of marginals while the bound is evaluated at the given matrix.

The second theorem compares $\Rr$ with the norm in \ref{C2}. It uses Sra's inequality on the simplex, \cite[Theorem 1.3]{Sra}, which is stated as \eqref{eq:SraQ} below.

\begin{theorem}\label{thm:orlicz}
Every nonzero vector $a\ge0$ satisfies $\Rr(a)\le\nG a$.
\end{theorem}

Together with Proposition~\ref{prop:rowbound} this gives another derivation of \ref{C2} from Sra's simplex inequality, in which the entropy method replaces the induction via H\"older's inequality. It also shows that the entropy bound of \cite[Theorem 5.4]{Sra} for random permutations is implied by, and in general weaker than, the bound $H(\sigma)\le\sum_i\Lambda(p_i)$ in Proposition~\ref{prop:entropy}. Moreover, the two estimates can now be combined row by row:
\begin{equation}\label{eq:min}
 \per A\le\prod_{i=1}^n\min\Bigl\{\nG{a_i},\ \sqrt2\prod_j(1-a_{ij})^{1-a_{ij}}\Bigr\}
\end{equation}
for row-stochastic $A$. Neither of the two separate product bounds yields \eqref{eq:min}.

Theorem~\ref{thm:orlicz} can be used to improve the constant in \eqref{eq:main} when a row has no large entry. For $0<m\le1$ let
\begin{equation}\label{eq:rho}
 \rho(m)=\begin{cases} m\,\Gamma\bigl(1+\tfrac1m\bigr)^{m}\,(1-m)^{-(1-m)/m},&m\le\frac13,\\[2pt] \sqrt2,&m>\frac13,\end{cases}
\end{equation}
and for integers $k\ge2$ put $\rho_k=\frac{(k!)^{1/k}}k\bigl(\frac k{k-1}\bigr)^{k-1}$. Then $\rho(1/k)=\rho_k$ for $k\ge3$, and $\rho_2=\sqrt2$.

\begin{theorem}\label{thm:bounded}
Let $A$ be a row-stochastic $n\times n$ matrix and let $m_i=\max_ja_{ij}$. Then
\begin{equation}\label{eq:bounded}
 \per A\le\prod_{i=1}^n\rho(m_i)\cdot\prod_{i,j}(1-a_{ij})^{1-a_{ij}} .
\end{equation}
In particular, if $k\ge2$ is an integer and all entries of $A$ are at most $1/k$, then $\per A\le\rho_k^{\,n}\,\F(A)$. Equality holds in the latter bound if and only if $k$ divides $n$ and, up to permutations of rows and columns, $A$ is a direct sum of $n/k$ copies of $\frac1kJ_k$.
\end{theorem}

If $B$ is a $0$--$1$ matrix with all row sums $k$, then $\F(\frac1kB)$ depends only on $n$ and $k$, and the theorem reduces to the Br\'egman--Minc inequality $\per B\le(k!)^{n/k}$. So Theorem~\ref{thm:bounded} contains both \eqref{eq:main} and the regular case of Br\'egman--Minc. The first values are $\rho_2=1.4142\ldots$, $\rho_3=1.3628\ldots$, $\rho_4=1.3116\ldots$, and $\rho_k=1+\frac{\log(2\pi k)-1}{2k}+O(k^{-2}\log^2k)$. For doubly stochastic $A$ with entries at most $1/k$, Gurvits \cite[eq.~(35)]{Gurvits11} had the base $e\,(k!)^{1/k}/k$, which is larger than $\rho_k$ and is below $\sqrt2$ only for $k\ge6$.

The next theorem describes the matrices that nearly attain \eqref{eq:main}.

\begin{theorem}\label{thm:structure}
There is a function $\omega:(0,\infty)\to(0,\infty)$ with $\omega(\varepsilon)\to0$ as $\varepsilon\to0$ such that the following holds. If $A$ is a row-stochastic $n\times n$ matrix with $\per A\ge e^{-\varepsilon n}\,2^{n/2}\F(A)$, then there are at least $(\frac12-\omega(\varepsilon))n$ pairwise disjoint pairs of rows and pairwise disjoint pairs of columns, matched to one another, such that in each of the corresponding $2\times2$ submatrices all four entries of $A$ differ from $\frac12$ by at most $\omega(\varepsilon)$.
\end{theorem}

The analogous statement for the bound $2^{n/2}\Be(A)$ and the matrix of Gibbs marginals was proved by Anari \cite[Sections 4--6]{Anari26}, as a step in his algorithm. His row stability estimate \cite[Lemma 9]{Anari26} is the case $p=a$ of Proposition~\ref{prop:stab} below, and our proof uses the same entropy encoding. New points are that $A$ itself is controlled, and not only the marginals, and that the row estimate has an explicit constant.

Finally, we compare $\F$ with the Bethe permanent. For $A\ge0$ let
\begin{equation}\label{eq:bethe}
 \beta(A,P)=\sum_{i,j}\Bigl(p_{ij}\log\frac{a_{ij}}{p_{ij}}+(1-p_{ij})\log(1-p_{ij})\Bigr),\qquad\Be(A)=\max_Pe^{\beta(A,P)},
\end{equation}
where $P$ ranges over the doubly stochastic matrices with $\supp P\subseteq\supp A$, and $\Be(A)=0$ if there are none. By \cite{Gurvits11} and \cite{AR}, $\Be(A)\le\per A\le2^{n/2}\Be(A)$ for all $A\ge0$. If $A$ is doubly stochastic, then $\F(A)=e^{\beta(A,A)}\le\Be(A)$, and so
\begin{equation}\label{eq:chain}
 \F(A)\le\Be(A)\le\per A\le2^{n/2}\F(A)\le2^{n/2}\Be(A).
\end{equation}

\begin{theorem}\label{thm:kappa}
Let $\kappa=\max_{0\le u\le1}(1-u)u^{-u}e^u=1.36224\ldots$. Every row-stochastic $n\times n$ matrix satisfies $\Be(A)<\kappa^n\F(A)$. The constant $\kappa$ is optimal, even for doubly stochastic matrices.
\end{theorem}

So replacing the optimal $P$ in \eqref{eq:bethe} by $A$ costs at most a factor $\kappa^n$, which is smaller than the factor $2^{n/2}$ in \eqref{eq:chain}.

Section~\ref{sec:further} contains two further consequences: a sharp bound for hafnians, that is, for matchings in graphs that need not be bipartite, and a refinement of the girth-dependent bound of Dong and Jain \cite{DJ}.

\subsection{Matrix scaling}\label{ss:scaling}

Let $\per A>0$. Deleting the entries of $A$ that lie on no positive diagonal does not change the permanent, and by Sinkhorn and Knopp \cite{SinkhornKnopp} the remaining matrix is $D_1BD_2$ with $B$ doubly stochastic and $D_1,D_2$ positive diagonal matrices. Therefore
\begin{equation}\label{eq:scaling}
 \det(D_1D_2)\,\F(B)\le\per A\le2^{n/2}\det(D_1D_2)\,\F(B).
\end{equation}
Gurvits and Samorodnitsky proposed the left side as an estimate of the permanent that requires only scaling, and conjectured that its worst-case accuracy is that of the Bethe permanent \cite[Remark 1.4]{GS14}. Theorem~\ref{thm:main} confirms this, since for both quantities the factor $2^{n/2}$ is attained at $\frac12J_2\oplus\dots\oplus\frac12J_2$. By Theorem~\ref{thm:bounded}, if the entries of $B$ are at most $1/k$, then $2^{n/2}$ may be replaced by $\rho_k^{\,n}$ in \eqref{eq:scaling}. Since $\per A/\Be(A)$ is invariant under scaling and $\F(B)\le\Be(B)$, we also get $\per A\le\rho_k^{\,n}\Be(A)$ in this case.

These statements do not give a new worst-case guarantee for general matrices. Deterministic algorithms with approximation factor $c^n$, $c<\sqrt2$, were found in 2026 by Anari \cite{Anari26} and by Narang and Perkins \cite{NP}, followed by $(1+\varepsilon)^n$ for every fixed $\varepsilon>0$ by Dong and Jain \cite{DJ2} and a subexponential factor by Kudria, Luo and Majid \cite{KLM}. Randomized approximation schemes have been known since \cite{JSV}. The point of \eqref{eq:main} is rather that a closed formula in the entries is sharp from both sides.

\subsection{Further related work}\label{ss:related}

\emph{Br\'egman--Minc type inequalities.} Schrijver \cite{SchrijverMinc} and Radhakrishnan \cite{Radhakrishnan} gave short proofs of the Br\'egman--Minc inequality, the latter by entropy. Soules \cite{Soules03,Soules05} extended it to nonnegative matrices, and the row factors in \cite{Soules05} are at least $\nG{a_i}$ by the triangle inequality, see \cite{Sra}. For rows normalized in $\ell_p$, the sharp bound was conjectured independently by Caputo, by Carlen, Lieb and Loss \cite{CLL} (who proved it for $p\ge2$), and by Samorodnitsky \cite{Samorodnitsky08}. It was proved by Bristiel and Caputo \cite{BristielCaputo}.

\emph{Bethe approximation.} The Bethe permanent was studied systematically by Vontobel \cite{Vontobel}. The lower bound $\Be(A)\le\per A$ is due to Gurvits \cite{Gurvits11}, and other proofs were given by Csikv\'ari \cite{Csikvari} and by Straszak and Vishnoi \cite{SV}. Huang, Kashyap and Vontobel \cite{HKV} prove bounds for the approximation of the Bethe permanent by finite graph covers. The bound $\per A\le2^{n/2}\Be(A)$ was conjectured in \cite{Gurvits11} and proved in \cite{AR}. It does not imply \ref{C1}, because $\F(A)\le\Be(A)$.

\begin{example}\label{ex:three}
Let $A=\frac15\left(\begin{smallmatrix}3&1&1\\1&3&1\\1&1&3\end{smallmatrix}\right)$, with $\per A=0.304$. Table~\ref{tab:three} lists the bounds discussed above. For $\frac13J_3$ both $\prod_i\Rr(a_i)$ and $\prod_i\nG{a_i}$ equal the permanent $2/9$, while \eqref{eq:main} gives $0.24831$.
\end{example}

\begin{table}[ht]
\centering
\begin{tabular}{@{}lc@{}}
\toprule
Upper bound for the matrix of Example~\ref{ex:three} & Value\\
\midrule
$\prod_i\Rr(a_i)$, Proposition~\ref{prop:rowbound} & 0.31077\\
$2^{3/2}\F(A)$, Theorem~\ref{thm:main} & 0.32274\\
$\prod_i\nG{a_i}$, \cite{Sra} & 0.33668\\
Fractional Bethe bound \cite[Theorem 6]{AR} & 0.36142\\
$2^{3/2}e^{\beta(A,P)}$ with Gibbs marginals $P$, \cite[Theorem 9]{AR} & 0.45563\\
$2^{3/2}\Be(A)$, \cite[Theorem 4]{AR} & 0.61094\\
\bottomrule
\end{tabular}
\medskip
\caption{Bounds for a $3\times3$ matrix with permanent $0.304$, rounded to five decimals.}
\label{tab:three}
\end{table}

\subsection{About the proofs}\label{ss:ideas}

The value $\Rr(a)$ is a maximum over $p$, and one has to control the discrepancy between $p$ and $a$. For Theorem~\ref{thm:row} we use that restricting two probability vectors to a random subset of density $t$ contracts their relative entropy by the factor $1-t$. This allows us to replace $p$ by $a$ inside $\Lambda$ at the cost of half of the relative entropy, and the other half pays for the removal of $p$ by the Gibbs variational principle. When all entries of $a$ are at most $0.405$, what remains follows from an inequality in one variable. This argument is too lossy near the extremal vector $(\frac12,\frac12)$. If $a$ has an entry $x\ge0.405$, we therefore split it off, treat it exactly by the binary entropy function, and apply the comparison only to the remaining coordinates. Convexity then reduces these to two coordinates and leads again to one variable.

Theorem~\ref{thm:orlicz} has a short proof. Conditioning on the first coordinate in the random ordering gives a recursion for $\Lambda$, and the inductive step turns out to be exactly Sra's inequality. For Theorem~\ref{thm:bounded} we insert a suitable test vector into Theorem~\ref{thm:orlicz} and use that $x/\varphi(x)$ is concave.

The proof of Theorem~\ref{thm:row} uses finitely many decimal inequalities between explicit elementary expressions. They are listed in Appendix~\ref{app:const}. Theorems~\ref{thm:row}, \ref{thm:main}, \ref{thm:structure} and~\ref{thm:kappa} are independent of \cite{Sra}. Theorem~\ref{thm:orlicz}, inequality \eqref{eq:min} and the part of Theorem~\ref{thm:bounded} concerning rows with $m_i\le\frac13$ rely on \cite[Theorem 1.3]{Sra}.

\subsection{Notation}
Throughout,
\[
 f(z)=(1-z)\log(1-z)=-z+\sum_{k\ge2}\frac{z^k}{k(k-1)}\quad(0\le z\le1),\qquad \eta(z)=-z\log z,
\]
so that $\log\F(A)=\sum_{i,j}f(a_{ij})$. We write $\Hc(a)=-\sum_jf(a_j)$, and $\D pa=\sum_{p_j>0}p_j\log(p_j/a_j)$ for the relative entropy. Continuous extensions are used at endpoints. A coordinate with $a_j=0$ has no effect on the statements about $\Rr(a)$, so in the proofs we assume $a_j>0$ for all $j$, while $p$ may have zeros.

\section{The random-order functional}\label{sec:entropy}

\subsection{Continuous time}
For $0<t<1$ let $S_t$ be the random subset of the index set that contains each index independently with probability $t$. Put
\begin{equation}\label{eq:L}
 L(p)=\int_0^1\frac{\E\,\eta(p(S_t))}t\,dt .
\end{equation}
Generate the random ordering $\pi$ by independent uniform labels, listed in decreasing order. Given that $j$ has label $t$, the set $\pi_{\ge j}$ is distributed as $S_t$ conditioned on $j\in S_t$. Hence
\[
 \sum_jp_j\E_\pi\log p(\pi_{\ge j})=\int_0^1\sum_jp_j\,\E\bigl[\log p(S_t)\mid j\in S_t\bigr]dt=\int_0^1\frac{\E[p(S_t)\log p(S_t)]}t\,dt=-L(p),
\]
and therefore
\begin{equation}\label{eq:LambdaL}
 \Lambda(p)=H(p)-L(p),\qquad\log\Rr(a)=\max_p\{-\D pa-L(p)\}.
\end{equation}
In particular, \eqref{eq:row} is equivalent to
\begin{equation}\label{eq:two-vector}
 \Hc(a)-\D pa-L(p)\le\tfrac12\log2\qquad\text{for all }p\text{ and }a .
\end{equation}

\begin{proposition}\label{prop:entropy}
Let $\sigma$ be a random permutation of $[n]$ and let $p_i$ be the law of $\sigma(i)$. Then $H(\sigma)\le\sum_i\Lambda(p_i)$.
\end{proposition}

This is contained in \cite[Section 4]{AR}. Here is the argument.

\begin{proof}
Reveal the values $\sigma(i)$ in a uniformly random order of the rows, independent of $\sigma$. Fix the order. When row $i$ is reached, let $U_i$ be the set of columns not used by earlier rows. It is determined by the values revealed so far, and it contains $\sigma(i)$. Entropy is at most cross-entropy with respect to the distribution $p_i(\cdot)/p_i(U_i)$ on $U_i$, so the conditional entropy of $\sigma(i)$ given the earlier values is at most $\E\log\bigl(p_i(U_i)/p_i(\sigma(i))\bigr)$. Sum over $i$ by the chain rule and average over the order. For fixed $\sigma$, the rows and hence the columns $\sigma(1),\dots,\sigma(n)$ appear in uniformly random order, and $U_i$ consists of $\sigma(i)$ and the columns after it. So, given $\sigma(i)=j$, the set $U_i$ is distributed as $\pi_{\ge j}$, and the average is $\Lambda(p_i)$.
\end{proof}

\subsection{Second derivatives}
The next lemma gives both the concavity of $\Lambda$ and the contraction of relative entropy that is behind Theorem~\ref{thm:row}.

\begin{lemma}\label{lem:hessian}
Let $r$ be a positive probability vector and $\sum_ih_i=0$. For $0<t<1$,
\[
 \frac1t\,\E\frac{h(S_t)^2}{r(S_t)}\le(1-t)\sum_i\frac{h_i^2}{r_i},
\]
where the term $S_t=\emptyset$ is zero.
\end{lemma}

\begin{proof}
Put $z_i=h_i/r_i$. For nonempty $S$, since $r(S)\le1$,
\[
 \sum_{i\in S}\frac{h_i^2}{r_i}-\frac{h(S)^2}{r(S)}
 =\frac1{r(S)}\sum_{\substack{i<j\\ i,j\in S}}r_ir_j(z_i-z_j)^2
 \ge\sum_{\substack{i<j\\ i,j\in S}}r_ir_j(z_i-z_j)^2 .
\]
Take $S=S_t$ and expectations. The claim follows from $\sum_{i<j}r_ir_j(z_i-z_j)^2=\sum_ih_i^2/r_i$.
\end{proof}

\begin{proof}[Proof of Proposition~\ref{prop:rowbound}]
Let $\per A>0$. Let $\sigma$ have the Gibbs distribution, in which a permutation has probability $\prod_ia_{i,\sigma(i)}/\per A$, and let $p_i=(p_{ij})_j$ be the law of $\sigma(i)$. Then $\log\per A=H(\sigma)+\sum_{i,j}p_{ij}\log a_{ij}$, and Proposition~\ref{prop:entropy} gives
\begin{equation}\label{eq:gibbs}
 \log\per A\le\sum_i\Bigl(\Lambda(p_i)+\sum_jp_{ij}\log a_{ij}\Bigr)\le\sum_i\log\Rr(a_i).
\end{equation}
At a positive $p$, the second derivative of $\Lambda=H-L$ in a direction $h$ with $\sum_ih_i=0$ is
\[
 -\sum_i\frac{h_i^2}{p_i}+\int_0^1\frac1t\,\E\frac{h(S_t)^2}{p(S_t)}\,dt\le-\frac12\sum_i\frac{h_i^2}{p_i},
\]
by Lemma~\ref{lem:hessian}. So $\Lambda-\frac12H$ is concave in the interior and, by continuity, on the simplex. As $H$ is strictly concave, so is $\Lambda$.
\end{proof}

\begin{remark}
From $\log z=\int_0^\infty(e^{-s}-e^{-sz})\frac{ds}s$ and $\E e^{-sp(S_t)}=\prod_i(1-t+te^{-sp_i})$ one can write $\Lambda(p)$ and its gradient as two-dimensional integrals of explicit functions. So $\Rr(a)$ can be computed numerically by concave maximization, without enumerating subsets.
\end{remark}

\subsection{Contraction and comparison}\label{sec:contraction}

\begin{lemma}\label{lem:contraction}
For a positive probability vector $a$, a probability vector $p$ and $0<t<1$,
\begin{equation}\label{eq:contraction}
 \frac1t\,\E\Bigl[p(S_t)\log\frac{p(S_t)}{a(S_t)}\Bigr]\le(1-t)\,\D pa .
\end{equation}
\end{lemma}

\begin{proof}
Let $r=a+\theta(p-a)$ and $h=p-a$. As functions of $\theta$, the two sides of \eqref{eq:contraction} with $p$ replaced by $r$ have second derivatives $\frac1t\E\,h(S_t)^2/r(S_t)$ and $(1-t)\sum_ih_i^2/r_i$. Both sides and their first derivatives vanish at $\theta=0$. Apply Lemma~\ref{lem:hessian}, integrate twice over $0\le\theta<1$, and use continuity at $\theta=1$.
\end{proof}

Lemma~\ref{lem:contraction} is an instance of the strong data processing inequality: the left side is the relative entropy of the images of $p$ and $a$ under the channel that sends $j$ to $S_t$ conditioned on $j\in S_t$, and the Dobrushin coefficient of this channel is at most $1-t$; see \cite{CIRRSZ} and \cite[Theorem 1]{PW}.

For a weight $w$ on $[0,1]$ let
\[
 L_w(p)=\int_0^1w(t)\frac{\E\,\eta(p(S_t))}t\,dt,\qquad
 B^w_j(a)=\int_0^1w(t)\,\E\bigl[\log a(S_t)\mid j\in S_t\bigr]dt ,
\]
and $c_w=1-\int_0^1w(t)(1-t)\,dt$. We need $w=1$, where $L_1=L$ and $c_1=\frac12$, and $w=1-t$, where we write $K=L_{1-t}$ and have $c_{1-t}=\frac23$.

\begin{proposition}\label{prop:comparison}
For $w\in\{1,1-t\}$, a positive probability vector $a$ and any probability vector $p$,
\begin{equation}\label{eq:comparison}
 -\D pa-L_w(p)\le c_w\log\sum_ja_j\exp\bigl(B^w_j(a)/c_w\bigr).
\end{equation}
\end{proposition}

\begin{proof}
Write $\log p(S_t)=\log a(S_t)+\log(p(S_t)/a(S_t))$ in $-L_w(p)$ and apply \eqref{eq:contraction} to the second term. This gives $-\D pa-L_w(p)\le\sum_jp_jB^w_j(a)-c_w\D pa$. The maximum of the right side over $p$ is the right side of \eqref{eq:comparison}.
\end{proof}

\section{Rows without a large entry}\label{sec:small}

\begin{proposition}\label{prop:small}
If $\max_ja_j\le0.405$, then $\Hc(a)-\D pa-L(p)\le\frac12\log2-5\cdot10^{-4}$ for every $p$.
\end{proposition}

Set $c=\frac2{15}$, $T=\frac{18}{25}$, $s_2=\sum_ja_j^2$, and
\[
 g(x)=1+\frac{x\log x}{1-x},\qquad h(x)=-\frac{f(x)}x=-\frac{(1-x)\log(1-x)}x .
\]

\begin{lemma}\label{lem:Bj}
If $\max_ja_j\le0.405$, then $-B^1_j(a)\ge g(a_j)+c\,(s_2-a_j^2)$ for every $j$.
\end{lemma}

\begin{proof}
Let $x=a_j$, $z=1-x$, $\ell=s_2-x^2$ and $v=1-t$. Conditioned on $j\in S_t$, the missing mass $Y=1-a(S_t)$ is a sum of the weights $a_i$, $i\ne j$, multiplied by independent Bernoulli variables with parameter $v$. So
\[
 \E Y=vz,\quad \Var Y=v(1-v)\ell,\quad \E(Y-vz)^3=v(1-v)(1-2v)\sum_{i\ne j}a_i^3 .
\]
Expand $-\log(1-Y)=\sum_{k\ge1}Y^k/k$, and bound $\E Y^k\ge(vz)^k$ by Jensen's inequality for $k\ge5$. After integration over $v$, the exact second and third moments exceed the corresponding Jensen terms by
\[
 \frac\ell2\int_0^1v(1-v)\,dv=\frac\ell{12},\qquad z\ell\int_0^1v^2(1-v)\,dv=\frac{z\ell}{12},
\]
as the third central moment integrates to zero. For the fourth moment let $m=vz$. From
\[
 Y^4-m^4-4m^3(Y-m)=(Y-m)^2(Y^2+2mY+3m^2)\ge3m^2(Y-m)^2
\]
we gain at least $\frac34z^2\ell\int_0^1v^3(1-v)\,dv=\frac{3z^2\ell}{80}$. Since $\int_0^1-\log(1-vz)\,dv=g(x)$, we get
\[
 -B_j^1(a)\ge g(x)+\Bigl(\frac{1+z}{12}+\frac{3z^2}{80}\Bigr)\ell .
\]
The bracket increases with $z$, and for $z\ge0.595$ it is at least $0.146>c$.
\end{proof}

\begin{lemma}\label{lem:scalar}
For $0\le x\le0.405$ let $W(x)=1+2T-2h(x)+2cx$. Then
\begin{equation}\label{eq:scalar}
 \tfrac12\exp\bigl(2[-g(x)+cx^2+T]\bigr)\le e^{-0.0011}\,W(x).
\end{equation}
\end{lemma}

\begin{proof}
The expansions
\[
 -g'(x)=\frac{-\log x-1+x}{(1-x)^2}=\sum_{k\ge2}\frac{(1-x)^{k-2}}k,\qquad
 -h'(x)=\frac{-\log(1-x)-x}{x^2}=\sum_{k\ge2}\frac{x^{k-2}}k
\]
show that $-g'$ decreases and $-h'$ increases. In particular $W$ is increasing, and $W(0)=0.44>0$. The logarithm of the left side of \eqref{eq:scalar} divided by $W(x)$ has positive derivative if and only if
\begin{equation}\label{eq:mono}
 (-g'(x)+2cx)\,W(x)>c-h'(x).
\end{equation}
Put $l_i=0.0675\,i$ and $r_i=l_i+0.0675$ for $0\le i\le5$. On $[l_i,r_i]$ the left side of \eqref{eq:mono} is at least $(-g'(r_i)+2cl_i)W(l_i)$ and the right side at most $c-h'(r_i)$, and Table~\ref{tab:mono} shows that the first number is always larger. So the ratio is increasing on $(0,0.405]$, and it suffices to check $x=0.405$, where its logarithm is $-0.001149\ldots$.
\end{proof}

\begin{table}[ht]
\centering
\begin{tabular}{@{}lcccccc@{}}
\toprule
$i$ & 0&1&2&3&4&5\\
\midrule
$(-g'(r_i)+2cl_i)W(l_i)>$ & .892&.810&.798&.812&.840&.879\\
$c-h'(r_i)<$ & .658&.684&.714&.747&.786&.830\\
\bottomrule
\end{tabular}
\medskip
\caption{Verification of \eqref{eq:mono} on six intervals.}
\label{tab:mono}
\end{table}

\begin{proof}[Proof of Proposition~\ref{prop:small}]
Multiply \eqref{eq:scalar} at $x=a_j$ by $a_j$ and sum over $j$. Since $\sum_ja_jW(a_j)=1+2T-2\sum_ja_jh(a_j)+2cs_2$ and $1+y\le e^y$,
\[
 \sum_ja_je^{-2g(a_j)+2ca_j^2}\le 2e^{-0.0011}\exp\Bigl(2cs_2-2\sum_ja_jh(a_j)\Bigr).
\]
By Lemma~\ref{lem:Bj}, $\sum_ja_je^{2B^1_j(a)}\le e^{-2cs_2}\sum_ja_je^{-2g(a_j)+2ca_j^2}$. Now apply \eqref{eq:comparison} with $w=1$ and $c_1=\frac12$, and use $\sum_ja_jh(a_j)=\Hc(a)$.
\end{proof}

\section{Rows with a large entry}\label{sec:large}

In this section $a$ has an entry $x\ge0.405$. For $x<1$ write
\[
 a=(x,ub),\quad u=1-x,\qquad p=(r,(1-r)q),
\]
with probability vectors $b$ and $q$ ($q$ is arbitrary if $r=1$). Put $s=\sum_jb_j^2$ and $v=1-s$. The aim is the following bound.

\begin{proposition}\label{prop:large}
Let $0.405\le x<1$, $\theta=2x-1$, and
\[
 \Delta(p,a)=\tfrac12\log2-\Hc(a)+\D pa+L(p).
\]
If $x\le0.7$, then $\Delta(p,a)\ge\frac16\theta^4+4.5\cdot10^{-5}\,v$. If $x\ge0.7$, then $\Delta(p,a)\ge4\cdot10^{-3}$.
\end{proposition}

\subsection{Splitting off the large entry}
Let $H_2(r)=\eta(r)+\eta(1-r)$. We claim that
\begin{equation}\label{eq:split}
 L(p)\ge\tfrac12H_2(r)+(1-r)K(q).
\end{equation}
Let $Q=q(S_t)$ on the remaining coordinates, so $\E Q=t$. If the first index is absent, which has probability $1-t$, use the identity $\eta((1-r)Q)=Q\,\eta(1-r)+(1-r)\eta(Q)$. If it is present, concavity of $\eta$ and $\eta(1)=0$ give $\eta(r+(1-r)Q)\ge(1-Q)\eta(r)$. Dividing by $t$ and integrating proves \eqref{eq:split}, since both $\int_0^1\frac{1-t}t\E Q\,dt$ and $\int_0^1\E(1-Q)\,dt$ equal $\frac12$.

Let
\[
 M(b)=\Bigl(\sum_jb_j\exp\bigl(\tfrac32B_j^{1-t}(b)\bigr)\Bigr)^{4/3}.
\]
By \eqref{eq:comparison} for $w=1-t$, $-\D qb-K(q)\le\frac12\log M(b)$. The chain rule for relative entropy and \eqref{eq:split} give
\begin{align}
 -\D pa-L(p)&\le\tfrac12\bigl[H_2(r)+r\log x^2+(1-r)\log(u^2M(b))\bigr]\label{eq:beforemax}\\
 &\le\tfrac12\log\bigl(x^2+u^2M(b)\bigr),\label{eq:aftermax}
\end{align}
where the last step maximizes over $r$, with unique maximizer $r=x^2/(x^2+u^2M(b))$.

\subsection{A moment bound}

\begin{lemma}\label{lem:moment}
$M(b)\le\bigl(1-\frac{(19-v)v}{32}\bigr)^{4/3}$.
\end{lemma}

\begin{proof}
If $b$ has one coordinate, then $v=0$ and $M(b)=1$. Otherwise fix $j$ and let $z=1-b_j$, $\ell=\sum_{i\ne j}b_i^2$, $m=\sum_{i\ne j}b_i^3$. Define a random variable $X$ as follows. With probability $\frac14$ let $X=0$. Otherwise choose $w\in[0,1]$ with density $2w$, select each $i\ne j$ independently with probability $w$, and let $X$ be the sum of the selected $b_i$. Then $\E\log(1-X)=\frac32B^{1-t}_j(b)$. The Bernoulli moments from the proof of Lemma~\ref{lem:Bj}, integrated against $\frac32w\,dw$, show that $m_k=\E X^k$ satisfies
\[
 m_1=\frac z2,\qquad m_2=\frac{3z^2+\ell}8,\qquad m_3=\frac{3z^3}{10}+\frac{9z\ell}{40}-\frac m{40}.
\]
Let $G(\rho)=\exp(\E\log(1-\rho X))=1-\sum_{k\ge1}d_k\rho^k$. This function is analytic for $|\rho|<1/z$, and in particular the series converges at $\rho=1$. Logarithmic differentiation gives
\begin{equation}\label{eq:recursion}
 kd_k=m_k-\sum_{i=1}^{k-1}d_im_{k-i}.
\end{equation}

We show by induction that $d_k\ge0$ for all $k$. Clearly $d_1\ge0$. Let $k\ge2$ and suppose that $d_1,\dots,d_{k-1}\ge0$. By the Cauchy--Schwarz inequality the ratios $m_i/m_{i-1}$ are nondecreasing in $i\ge1$, where $m_0=1$. Hence, using \eqref{eq:recursion} for $k-1$,
\[
 \sum_{i=1}^{k-1}d_im_{k-i}\le\frac{m_k}{m_{k-1}}\sum_{i=1}^{k-1}d_im_{k-1-i}
 =\frac{m_k}{m_{k-1}}\bigl(m_{k-1}-(k-2)d_{k-1}\bigr)\le m_k ,
\]
and so $d_k\ge0$.

From \eqref{eq:recursion}, $d_1=\frac z2$, $d_2=\frac{z^2+\ell}{16}$ and
\[
 d_3=\frac{13z^3+21z\ell-4m}{480}\ge\frac{z\ell}{16},
\]
because $\ell\le z^2$ and $m\le z\ell$. Therefore $\exp(\frac32B^{1-t}_j(b))=G(1)\le1-d_1-d_2-d_3$. We average over $j$ with weights $b_j$. Here $\sum_jb_jz=v$ and $\sum_jb_j(z^2+\ell)=v$, while
\[
 \sum_jb_jz\ell=sv-\sum_jb_j^3(1-b_j)=sv-\sum_{i<j}b_ib_j(b_i^2+b_j^2)\ge sv-s\sum_{i<j}b_ib_j=\frac{sv}2 .
\]
Hence $\sum_jb_j\exp(\frac32B^{1-t}_j(b))\le1-\frac v2-\frac v{16}-\frac{sv}{32}=1-\frac{(19-v)v}{32}$.
\end{proof}

\begin{lemma}\label{lem:envelope}
$M(b)\le d(s)$, where
\begin{equation}\label{eq:d}
 d(s)=\begin{cases}0.335+0.65\,s,&0\le s\le\frac12,\\[2pt] 1-0.79\,v+0.22\,v^2,&\frac12\le s\le1.\end{cases}
\end{equation}
Moreover $d$ is continuous, $d(s)\ge0.30+0.65\,s$, and the inequality $M(b)\le d(s)$ is strict if $v>0$.
\end{lemma}

\begin{proof}
Let $P(v)=1-\frac{(19-v)v}{32}$ and $\Phi=P^{4/3}$. Then
\[
 \Phi''=\tfrac49P^{-2/3}(P')^2+\tfrac1{12}P^{1/3}>0,
\]
so on $[\frac12,1]$ the function $\Phi$ lies below its chord, and $\Phi(\frac12)<0.66$, $\Phi(1)<0.335$. On $[0,\frac12]$ we have $\Phi(0)=1$, $\Phi'(0)=-\frac{19}{24}<-0.79$, and $\Phi''<0.44$ because $P>0.7$ and $|P'|\le\frac{19}{32}$. Taylor's inequality gives the second case. Both formulas equal $0.66$ at $s=\frac12$. The lower bound for $d$ is clear for $s\le\frac12$. For $s\ge\frac12$ it reads $0.05-0.14v+0.22v^2\ge0$, and the discriminant is negative.
\end{proof}

By \eqref{eq:aftermax} and Lemma~\ref{lem:envelope}, $2\Delta(p,a)\ge\Gamma(x,b)$, where
\begin{equation}\label{eq:Gamma}
 \Gamma(x,b)=\log2+2f(x)+2\sum_jf(ub_j)-\log\bigl(x^2+u^2d(s)\bigr).
\end{equation}

\subsection{Very large entries}

\begin{lemma}\label{lem:monox}
For fixed $b$, the function $x\mapsto\Gamma(x,b)$ is increasing on $[0.7,1)$.
\end{lemma}

\begin{proof}
Half of its derivative is
\[
 -\log u+\sum_jb_j\log(1-ub_j)-\frac{x-ud(s)}{x^2+u^2d(s)} .
\]
Concavity of the logarithm gives $\log(1-ub_j)\ge b_j\log(1-u)=b_j\log x$. The function
\[
 d\mapsto\frac{x-ud}{x^2+u^2d}=-\frac1u+\frac{x+x^2/u}{x^2+u^2d}
\]
is decreasing and convex. With $\bar d(s)=0.30+0.65s\le d(s)$, half the derivative is therefore at least
\[
 e_s(x)=-\log u+s\log x-\frac{x-u\bar d(s)}{x^2+u^2\bar d(s)},
\]
which is concave in $s$. It suffices to show $e_0>0$ and $e_1>0$. At $x=0.7$ we have $e_0>0.024$ and $e_1>0.12$. For fixed $\bar d$, the derivative in $x$ of the fraction is at most $(1+\bar d)/x^2$. For $x\ge0.7$ this is at most $1.3/0.49<\frac{10}3\le\frac1u$ if $s=0$, and at most $1.95/0.49<\frac{100}{21}\le\frac1u+\frac1x$ if $s=1$. So $e_0$ and $e_1$ are increasing on $[0.7,1)$.
\end{proof}

\subsection{Reducing the tail to two coordinates}
From now on $0.405\le x\le0.7$, so $0.3\le u\le0.595$. By the power series of $f$, the function $\psi(\tau)=f(u\tau)/\tau$, with $\psi(0)=-u$, is convex on $[0,1]$.

\emph{The range $s\le\frac12$.} By Jensen's inequality with weights $b_j$, $\sum_jf(ub_j)=\sum_jb_j\psi(b_j)\ge\psi(s)$. We have
\[
 2\psi'(s)=\frac{2[-\log(1-us)-us]}{s^2}\le\frac{u^2}{1-us}\le\frac{0.65\,u^2}{x^2+u^2d(s)} .
\]
The last step uses $d(s)\le0.66$ and $s\le\frac12$, which reduce it to $(1-u)^2+0.66u^2\le0.65(1-\frac u2)$. This holds on $[0.3,0.6]$ by convexity and its validity at the endpoints. Thus
\[
 s\longmapsto\log2+2f(x)+2\psi(s)-\log(x^2+u^2d(s))
\]
is nonincreasing on $[0,\frac12]$. Its value at $s=\frac12$ is $\Gamma(x,(\frac12,\frac12))$, and hence
\begin{equation}\label{eq:smalls}
 \Gamma(x,b)\ge\Gamma\bigl(x,(\tfrac12,\tfrac12)\bigr)\qquad(s\le\tfrac12).
\end{equation}

\emph{The range $s\ge\frac12$.} Let $y=\frac12(1+\sqrt{2s-1})$, so that $y^2+(1-y)^2=s$. Let $\beta$ be the largest coordinate of $b$. Then $\beta\ge s\ge\frac12$ and $s\le\beta^2+(1-\beta)^2$, so $\beta\ge y$, and every other coordinate is at most $1-y$. The secant line of $\psi$ through $1-y$ and $y$ (the tangent if $y=\frac12$) lies below $\psi$ outside $(1-y,y)$, hence at every $b_j$. Average it with weights $b_j$. The mean of the $b_j$ under these weights is $s$, which is also the mean of $y,1-y$ under the weights $y,1-y$. Therefore
\begin{equation}\label{eq:two}
 \sum_jf(ub_j)\ge y\,\psi(y)+(1-y)\,\psi(1-y)=f(uy)+f(u(1-y)),
\end{equation}
that is, $\Gamma(x,b)\ge\Gamma(x,(y,1-y))$.

\subsection{The final inequality}
Let $D_0=x^2+u^2$, $\lambda=u^2/D_0$ and $\theta=2x-1$. Then
\begin{equation}\label{eq:binary}
 \log2+2f(x)+2f(u)-\log D_0=(1+\theta)\log(1+\theta)+(1-\theta)\log(1-\theta)-\log(1+\theta^2)\ge\tfrac13\theta^4 .
\end{equation}
Indeed the first two terms on the right sum to $\sum_{k\ge1}\frac{\theta^{2k}}{k(2k-1)}\ge\theta^2+\frac16\theta^4$, and $\log(1+\theta^2)\le\theta^2-\frac12\theta^4+\frac13\theta^6\le\theta^2-\frac16\theta^4$.

Let $0\le v\le\frac12$ and $y=\frac12(1+\sqrt{1-2v})$, so $v=2y(1-y)$. By \eqref{eq:Gamma} and \eqref{eq:binary},
\begin{equation}\label{eq:JD}
 \Gamma(x,(y,1-y))\ge\tfrac13\theta^4+J(v)-R(v),
\end{equation}
where
\begin{align*}
 J(v)&=-\log\bigl(1-\lambda(0.79v-0.22v^2)\bigr),\\
 R(v)&=2\bigl[f(u)-f(uy)-f(u(1-y))\bigr].
\end{align*}

\begin{lemma}\label{lem:final}
For $0.3\le u\le0.595$ and $0\le v\le\frac12$, $J(v)-R(v)\ge1.8\cdot10^{-4}\,v$.
\end{lemma}

\begin{proof}
Let $G=J-R$; then $G(0)=0$.

\emph{Step 1: $G'''\le0$.} Put $\alpha=\lambda(0.79v-0.22v^2)$. Then $\alpha''=-0.44\lambda$ and
\[
 J'''=\frac{\alpha'\bigl[2(\alpha')^2-1.32\lambda(1-\alpha)\bigr]}{(1-\alpha)^3}.
\]
Here $\alpha'>0$, and $(\alpha')^2-0.66\lambda(1-\alpha)$ equals $\lambda(0.6241\lambda-0.66)<0$ at $v=0$ and has derivative $-0.22\lambda\alpha'\le0$. So $J'''\le0$. Next, $(2y-1)^2=1-2v$ gives
\[
 y^k+(1-y)^k=2^{1-k}\sum_{j\ge0}\binom k{2j}(1-2v)^j ,
\]
whose third derivative in $v$ is nonpositive. In the power series of $f$ all coefficients of order at least two are positive, and the linear terms cancel in $R$. So $R'''\ge0$; termwise differentiation is justified by uniform convergence, since $u<1$.

\emph{Step 2: reduction to two values.} Since $G''$ is nonincreasing, there is $v_1\in[0,\frac12]$ such that $G$ is convex on $[0,v_1]$ and concave on $[v_1,\frac12]$. Let $\mu=\min\{G'(0),2G(\frac12)\}$ and suppose $\mu\ge0$. On $[0,v_1]$ we have $G(v)\ge G'(0)v\ge\mu v$. On $[v_1,\frac12]$, $G$ lies above the chord joining two points that are on or above the line $\mu v$. Hence $G(v)\ge\mu v$ on $[0,\frac12]$.

\emph{Step 3: the derivative at zero.} We have $J'(0)=0.79\lambda$ and $R'(0)=-u\log(1-u)$, so
\[
 G'(0)=\lambda\,(0.79-\chi(u)),\qquad \chi(u)=\frac{((1-u)^2+u^2)(-\log(1-u))}u=\int_0^1\frac{(1-u)^2+u^2}{1-\tau u}\,d\tau .
\]
The integrand is a sum of squares of affine functions divided by a positive affine function, so $\chi$ is convex. Since $\chi(0.3)<0.690$ and $\chi(0.595)<0.788$, we get $G'(0)\ge0.002\lambda\ge0.002u^2$.

\emph{Step 4: the value at one half.} Since $0.79\cdot\frac12-0.22\cdot\frac14=0.34$,
\[
 \frac{J(1/2)}{u^2}=\int_0^{0.34}\frac{d\tau}{(1-u)^2+(1-\tau)u^2}\ge R_1(u):=\frac{0.17}{(1-u)^2+0.915u^2}+\frac{0.17}{(1-u)^2+0.745u^2},
\]
by convexity in $\tau$ and the midpoint rule on two equal intervals. For $\varrho\in\{1.915,1.745\}$, the second derivative of $(1-2u+\varrho u^2)^{-1}$ is $\bigl(6(1-\varrho u)^2-2(\varrho-1)\bigr)/(1-2u+\varrho u^2)^3$, which is negative on $[0.3,0.6]$. So $R_1$ is concave there. On the other hand,
\[
 \frac{R(1/2)}{u^2}=\frac{2[f(u)-2f(u/2)]}{u^2}=2\sum_{k\ge2}\frac{1-2^{1-k}}{k(k-1)}u^{k-2}=:R_2(u)
\]
is convex. At $u=0.3$, $R_1>0.602$ and $R_2<0.592$. At $u=0.6$, $R_1>0.744$ and $R_2<0.738$. Hence $R_1-R_2\ge0.006$ on $[0.3,0.6]$, and $2G(\frac12)\ge0.012u^2$.

Therefore $\mu\ge0.002u^2\ge1.8\cdot10^{-4}$.
\end{proof}

\begin{proof}[Proof of Proposition~\ref{prop:large}]
Let $x\le0.7$. If $s\ge\frac12$, then \eqref{eq:two}, \eqref{eq:JD} and Lemma~\ref{lem:final} give $\Gamma(x,b)\ge\frac13\theta^4+1.8\cdot10^{-4}v$. If $s\le\frac12$, then \eqref{eq:smalls} and the same estimate at $v=\frac12$ give $\Gamma(x,b)\ge\frac13\theta^4+9\cdot10^{-5}$. In both cases $\Gamma(x,b)\ge\frac13\theta^4+9\cdot10^{-5}v$, and $2\Delta(p,a)\ge\Gamma(x,b)$. If $x\ge0.7$, then Lemma~\ref{lem:monox} gives $\Gamma(x,b)\ge\Gamma(0.7,b)\ge\frac13(0.4)^4>0.008$.
\end{proof}

\section{Proof of Theorems~\ref{thm:row} and~\ref{thm:main}}\label{sec:proofs}

\begin{proof}[Proof of Theorem~\ref{thm:row}]
We prove \eqref{eq:two-vector}. If $a$ has a single coordinate, the left side is $0$. Otherwise the inequality is Proposition~\ref{prop:small} or Proposition~\ref{prop:large}, applied with $x=\max_ja_j$. If equality holds for some $p$, then $x\in[0.405,0.7]$, $\theta=0$ and $v=0$. So $a=(\frac12,\frac12)$ and $M(b)=1$, and equality in \eqref{eq:aftermax} forces $r=\frac12$, that is, $p=a$. Conversely, for $p=a=(\frac12,\frac12)$ we have $\Hc(a)=\log2$ and $L(p)=\int_0^12(1-t)\frac{\log2}2\,dt=\frac12\log2$, so equality holds.
\end{proof}

\begin{proof}[Proof of Theorem~\ref{thm:main}]
The inequality follows from Proposition~\ref{prop:rowbound} and Theorem~\ref{thm:row}. Suppose that equality holds. Since $\F(A)>0$, we have $\per A>0$, and both inequalities in \eqref{eq:gibbs} and \eqref{eq:row} are equalities for every row. So every row of $A$ has exactly two nonzero entries, both $\frac12$, and $p_i=a_i$ for all $i$. The matrix $(p_{ij})$ is doubly stochastic, so every column of $A$ also has exactly two entries $\frac12$. The support graph is therefore a disjoint union of cycles of lengths $2k_1,\dots,2k_m$ with $k_i\ge2$ and $\sum_ik_i=n$. Each cycle has two perfect matchings, so $\per A=2^{m-n}$, whereas $2^{n/2}\F(A)=2^{-n/2}$. Thus $m=n/2$ and all $k_i=2$, which is the asserted structure. The same computation shows that these matrices attain equality.
\end{proof}

\section{Comparison with the Orlicz norm}\label{sec:orlicz}

Let $h(x)=-\log\varphi(x)=x\log\Gamma(1+1/x)$ for $x>0$, so $h(1)=0$. For $n\ge2$ and a positive probability vector $a=(a_1,\dots,a_n)$, Sra's inequality \cite[Theorem 1.3]{Sra} is
\begin{equation}\label{eq:SraQ}
 \sum_{j=1}^nQ_j(a)\le1,\qquad Q_j(a)=\varphi(a_j)^n\prod_{i\ne j}\varphi\Bigl(\frac{a_j}{1-a_i}\Bigr)^{-1}.
\end{equation}

\begin{proposition}\label{prop:LambdaH}
For all probability vectors $p$ and all positive probability vectors $q$ on the same finite set, $\Lambda(p)\le\sum_jp_j\,h(q_j)$.
\end{proposition}

\begin{proof}
We use induction on the size $n$ of the set. For $n=1$ both sides vanish. Let $n\ge2$. For $p_i<1$ let $p^{(i)}$ be the probability vector $(p_j/(1-p_i))_{j\ne i}$, and define $q^{(i)}$ in the same way. Condition on the first element $i$ of the random ordering in \eqref{eq:Lambda}. Its own term is $-p_i\log p_i$. The remaining elements are in uniformly random order, and the ratios $p(\pi_{\ge j})/p_j$ do not change when $p$ is rescaled. Therefore
\begin{equation}\label{eq:recLambda}
 \Lambda(p)=\frac1n\sum_{i=1}^n\Bigl(-p_i\log p_i+(1-p_i)\Lambda(p^{(i)})\Bigr),
\end{equation}
where the second term is zero if $p_i=1$. The induction hypothesis for $p^{(i)}$ and $q^{(i)}$ gives
\[
 \Lambda(p)\le\frac1n\sum_jp_j\Bigl(-\log p_j+\sum_{i\ne j}h\Bigl(\frac{q_j}{1-q_i}\Bigr)\Bigr)
 =\sum_jp_jh(q_j)+\frac1n\sum_jp_j\log\frac{Q_j(q)}{p_j},
\]
because $\log Q_j(q)=-n\,h(q_j)+\sum_{i\ne j}h(q_j/(1-q_i))$. By Jensen's inequality and \eqref{eq:SraQ}, the last sum is at most $\log\sum_jQ_j(q)\le0$.
\end{proof}

\begin{proof}[Proof of Theorem~\ref{thm:orlicz}]
We may assume that $a$ is positive. By Proposition~\ref{prop:LambdaH}, for every positive probability vector $q$,
\begin{equation}\label{eq:test}
 \log\Rr(a)\le\max_p\sum_jp_j\bigl(h(q_j)+\log a_j\bigr)=\max_j\log\frac{a_j}{\varphi(q_j)} .
\end{equation}
For $q_j=\varphi^{-1}(a_j/\nG a)$ every term on the right equals $\log\nG a$.
\end{proof}

\begin{remark}
If $q$ is uniform on $n$ points, Proposition~\ref{prop:LambdaH} says that $\Lambda(p)\le\frac1n\log n!$, with equality for uniform $p$. This is the inequality behind the entropy proof of the Br\'egman--Minc theorem.
\end{remark}

\section{Rows with bounded entries}\label{sec:bounded}

In this section $\gamma(x)=\log\frac x{\varphi(x)}=\log x+h(x)$ and $w(x)=-f(x)/x$ for $0<x\le1$. Then $\rho(m)=e^{\gamma(m)+w(m)}$ for $m\le\frac13$.

\begin{lemma}\label{lem:gamma}
\begin{enumerate}[label=\textup{(\roman*)}]
\item $\gamma$ is increasing and concave, $e^{\gamma}$ is concave, and $\gamma(0+)=-1$.
\item $\vartheta(x)=x\gamma'(x)$ is increasing, and $\vartheta(\frac13)=\frac{\log6}3+\gamma_{\mathrm E}-\frac56=0.34113\ldots$, where $\gamma_{\mathrm E}$ is Euler's constant.
\item $w$ is decreasing with $w(0+)=1$, and $-w'(x)=\frac{-\log(1-x)-x}{x^2}$ is increasing.
\end{enumerate}
\end{lemma}

\begin{proof}
(i) By \cite[Lemma 2.1]{Sra}, a consequence of Weierstrass's product, $h(x)=-\gamma_{\mathrm E}+\int_0^1\frac{\varpi(t)}{x+t}\,dt$ with $\varpi(t)=t\lfloor1/t\rfloor\in[0,1]$. Since $\frac1x=\frac1{1+x}+\int_0^1\frac{dt}{(x+t)^2}$,
\[
 \gamma'(x)=\frac1{1+x}+\int_0^1\frac{1-\varpi(t)}{(x+t)^2}\,dt ,
\]
which is positive and decreasing. Substituting $y=1/(x+t)$, we may write $\gamma'(x)=\int_0^{1/x}\chi(y)\,dy$ and $-\gamma''(x)=2\int_0^{1/x}y\,\chi(y)\,dy$ with a function $0\le\chi\le1$ (equal to $1$ for $y<\frac1{1+x}$). As $\bigl(\int\chi\bigr)^2=2\int\chi(y)\int_0^y\chi(y')\,dy'\,dy\le2\int y\chi(y)\,dy$, we get $(e^\gamma)''=e^\gamma(\gamma''+(\gamma')^2)\le0$. Stirling's formula gives $\varphi(x)/x\to e$ as $x\to0$.

(ii) Let $N=1/x$ and let $\Psi$ be the digamma function. Then $\vartheta=1+\frac1N\log\Gamma(1+N)-\Psi(1+N)$, and
\[
 -N^2\frac{d\vartheta}{dN}=Z(N):=\log\Gamma(1+N)-N\Psi(1+N)+N^2\Psi'(1+N).
\]
Here $Z(0)=0$ and $Z'(N)=N\frac d{dN}\bigl(N\Psi'(1+N)\bigr)$. Since
\[
 N\Psi'(1+N)=\int_0^\infty\frac{Nt\,e^{-Nt}}{e^t-1}\,dt=\int_0^\infty e^{-s}\,\frac{s/N}{e^{s/N}-1}\,ds
\]
and $y/(e^y-1)$ is decreasing, $N\Psi'(1+N)$ increases with $N$. So $Z\ge0$, and $\vartheta$ is decreasing in $N$. The value at $N=3$ follows from $\Psi(4)=\frac{11}6-\gamma_{\mathrm E}$.

(iii) This follows from $w(x)=1-\sum_{k\ge2}\frac{x^{k-1}}{k(k-1)}$.
\end{proof}

\begin{proposition}\label{prop:bounded}
Let $a$ be a probability vector with $m=\max_ja_j\le\frac13$. Then $\Rr(a)\le\rho(m)\prod_j(1-a_j)^{1-a_j}$, with equality only if all nonzero entries of $a$ equal $m$.
\end{proposition}

\begin{proof}
Assume that $a$ is positive. We construct a test vector for \eqref{eq:test}. Let $\mu(x)=\gamma(m)-\gamma(x)\ge0$ for $0<x\le m$, define $c\ge0$ by $\sum_ja_je^{-\mu(a_j)}=e^{-c}$, and put $q_j=a_je^{c-\mu(a_j)}$. This is a probability vector, and
\[
 \log\frac{a_j}{\varphi(q_j)}=\gamma(q_j)-\log\frac{q_j}{a_j}=\gamma(m)-c+\gamma(q_j)-\gamma(a_j).
\]
Let $\vartheta=\vartheta(m)$. If $q_j>a_j$, then concavity of $\gamma$ and monotonicity of $x\gamma'(x)$ give
\[
 \gamma(q_j)-\gamma(a_j)\le\gamma'(a_j)(q_j-a_j)=\vartheta(a_j)\bigl(e^{c-\mu(a_j)}-1\bigr)\le\vartheta\,(e^c-1),
\]
and if $q_j\le a_j$ the left side is nonpositive. Hence \eqref{eq:test} yields
\begin{equation}\label{eq:boundc}
 \log\Rr(a)\le\gamma(m)-c+\vartheta(e^c-1).
\end{equation}

Let $s=1-e^{-c}=\sum_ja_j(1-e^{-\mu(a_j)})$. By Lemma~\ref{lem:gamma}, $\mu(a_j)<\gamma(\frac13)+1<0.4987$, so $0\le s<0.393$, and $\vartheta\le\vartheta(\frac13)<0.3412$. We claim that
\begin{equation}\label{eq:sclaim}
 c-\vartheta(e^c-1)=-\log(1-s)-\frac{\vartheta s}{1-s}\ge(1-\vartheta)s .
\end{equation}
Indeed, this is equivalent to $-\log(1-s)-s\ge\frac{\vartheta s^2}{1-s}$. The left side is at least $s^2(\frac12+\frac s3)$, and $\frac12+\frac s3\ge\frac{0.3412}{1-s}$ holds on $[0,0.393]$, because the right side is convex and the inequality holds at both endpoints.

On the other hand, concavity of $e^\gamma$ gives $1-e^{-\mu(x)}=\frac{e^{\gamma(m)}-e^{\gamma(x)}}{e^{\gamma(m)}}\ge\gamma'(m)(m-x)$, and Lemma~\ref{lem:gamma}(iii) gives $w(x)-w(m)\le-w'(m)(m-x)$. Since $\gamma'$ and $-\vartheta$ are decreasing and $-w'$ is increasing,
\[
 (1-\vartheta(m))\,\gamma'(m)\ge\bigl(1-\vartheta(\tfrac13)\bigr)\,3\,\vartheta(\tfrac13)>0.674>0.6492>-w'(\tfrac13)\ge-w'(m).
\]
Therefore $(1-\vartheta)(1-e^{-\mu(x)})\ge w(x)-w(m)$ for $0<x\le m$, strictly for $x<m$. Averaging over $x=a_j$ with weights $a_j$ and using \eqref{eq:boundc} and \eqref{eq:sclaim}, we obtain
\[
 \log\Rr(a)\le\gamma(m)-\sum_ja_j\bigl(w(a_j)-w(m)\bigr)=\log\rho(m)+\sum_jf(a_j),
\]
with strict inequality if some $a_j<m$.
\end{proof}

\begin{proof}[Proof of Theorem~\ref{thm:bounded}]
Inequality \eqref{eq:bounded} follows from Proposition~\ref{prop:rowbound}, using Proposition~\ref{prop:bounded} for rows with $m_i\le\frac13$ and Theorem~\ref{thm:row} for the others. For $m\le\frac13$,
\[
 (\log\rho)'(m)=\gamma'(m)+w'(m)\ge3\,\vartheta(\tfrac13)+w'(\tfrac13)>0 ,
\]
so $\rho$ is increasing on $(0,\frac13]$. This gives the bound with $\rho_k$ for $k\ge3$. For $k=2$ it is Theorem~\ref{thm:main}, including the equality cases.

Let $k\ge3$ and suppose that equality holds. Since $\rho$ is strictly increasing, every row has $m_i=\frac1k$, and by Proposition~\ref{prop:bounded} all its nonzero entries equal $\frac1k$. So $kA$ is a $0$--$1$ matrix with row sums $k$ and $\per(kA)=(k!)^{n/k}$, and the equality case of the Br\'egman--Minc inequality \cite{Bregman} gives the asserted structure. Conversely, $\per(\frac1kJ_k)=k!\,k^{-k}=\rho_k^{\,k}\,\F(\frac1kJ_k)$.
\end{proof}

\section{Stability}\label{sec:stability}

For probability vectors $p,a$ with $\supp p\subseteq\supp a$ let
\begin{equation}\label{eq:Delta}
 \Delta(p,a)=\tfrac12\log2-\Hc(a)+\D pa+L(p)\ge0
\end{equation}
be the deficit in \eqref{eq:two-vector}. For a pair $j\ne k$ let $e_{jk}=\frac12(e_j+e_k)$, and let $\delta(a)=\min_{j\ne k}\Vert a-e_{jk}\Vert_1$. Vectors with one coordinate are padded with a zero.

\begin{proposition}\label{prop:stab}
$\Delta(p,a)\ge2\cdot10^{-6}\,\delta(a)^4$ for all $p$ and $a$. Consequently every row-stochastic $A$ with rows $a_1,\dots,a_n$ satisfies
\begin{equation}\label{eq:stab}
 \per A\le2^{n/2}\F(A)\exp\Bigl(-2\cdot10^{-6}\sum_{i=1}^n\delta(a_i)^4\Bigr),
\end{equation}
and the exponent $4$ cannot be replaced by a smaller one, even for doubly stochastic matrices.
\end{proposition}

\begin{proof}
Let $c_0=2\cdot10^{-6}$. Note that $\delta(a)\le2$ and $16c_0<10^{-4}$. If $\max_ja_j\le0.405$ or $\max_ja_j\ge0.7$, the claim follows from Propositions~\ref{prop:small} and~\ref{prop:large}, or trivially if $a$ has one coordinate. Otherwise write $a=(x,ub)$ as in Section~\ref{sec:large}, with $x=\max_ja_j$, and let $\beta$ be the largest coordinate of $b$. Since $\beta\ge s$, we have $1-\beta\le v$. Comparing $a$ with $e_{jk}$, where $j$ and $k$ are the coordinates of $x$ and $u\beta$,
\begin{equation}\label{eq:deltaa}
 \delta(a)\le|x-\tfrac12|+|u\beta-\tfrac12|+u(1-\beta)\le|\theta|+2u(1-\beta)\le|\theta|+1.2\,v .
\end{equation}
Hence $\delta(a)^4\le8\theta^4+16.6\,v$, and $c_0\delta(a)^4\le\frac16\theta^4+4.5\cdot10^{-5}v\le\Delta(p,a)$. Inequality \eqref{eq:stab} follows from \eqref{eq:gibbs}.

For the last assertion take a direct sum of $n/2$ blocks $\frac12\left(\begin{smallmatrix}1+\theta&1-\theta\\1-\theta&1+\theta\end{smallmatrix}\right)$. Each row has $\delta(a_i)=|\theta|$, and by the identity in \eqref{eq:binary}, $\log(2^{n/2}\F(A)/\per A)=\frac n2(\frac23\theta^4+O(\theta^6))$.
\end{proof}

For Theorem~\ref{thm:structure} we also need to control $p$.

\begin{lemma}\label{lem:close}
There is an absolute constant $C$ such that for all $p$ and $a$ there is a pair $j\ne k$ with
\[
 \Vert a-e_{jk}\Vert_1\le C\Delta(p,a)^{1/4}\quad\text{and}\quad\Vert p-e_{jk}\Vert_1\le C\Delta(p,a)^{1/4}.
\]
\end{lemma}

\begin{proof}
Let $\Delta=\Delta(p,a)$. If $\Delta\ge10^{-6}$ the claim is trivial for large $C$. Let $\Delta<10^{-6}$. By Propositions~\ref{prop:small} and~\ref{prop:large}, $x=\max_ja_j$ lies in $(0.405,0.7)$, $|\theta|\le(6\Delta)^{1/4}<0.05$ and $v\le\Delta/(4.5\cdot10^{-5})<0.03$. Let $j,k$ be as in \eqref{eq:deltaa}. The bound for $a$ follows from \eqref{eq:deltaa}, since $v\le1$ gives $v\le v^{1/4}$.

Retaining the term lost in the maximization over $r$ in \eqref{eq:aftermax}, we get
\[
 2\Delta\ge\Gamma(x,b)+D_2(r\Vert r_*)\ge D_2(r\Vert r_*)\ge2(r-r_*)^2,\qquad r_*=\frac{x^2}{x^2+u^2M(b)},
\]
where $r=p_j$ and $D_2$ is the binary relative entropy; the last step is Pinsker's inequality. Keep only the largest coordinate $\beta$ of $b$ in the definition of $M(b)$. As $b(S_t)\ge\beta$ whenever this coordinate belongs to $S_t$, we obtain $M(b)\ge(\beta\cdot\beta^{3/4})^{4/3}=\beta^{7/3}\ge1-\frac73v$. Since $x^2-u^2=\theta$ and $x\ge0.405$,
\[
 |r_*-\tfrac12|=\frac{|x^2-u^2M(b)|}{2(x^2+u^2M(b))}\le4\bigl(|\theta|+\tfrac73v\bigr).
\]
So $|p_j-\frac12|\le C'\Delta^{1/4}$. Next, $u\beta\ge0.475\cdot0.97>0.405$. Since Section~\ref{sec:large} requires only that the distinguished entry be at least $0.405$, the same argument with $u\beta$ in the role of $x$ gives $|p_k-\frac12|\le C'\Delta^{1/4}$. Finally, $\Vert p-e_{jk}\Vert_1\le2|p_j-\frac12|+2|p_k-\frac12|$.
\end{proof}

We also need a lower bound for $\Lambda$, in which the idea of comparing sums with $\int\log$ is taken from \cite[Lemma 12]{Anari26}.

\begin{lemma}\label{lem:Llower}
Every probability vector satisfies $L(p)\le1$. If $j\ne k$ and $q=1-p_j-p_k$, then
\[
 -L(p)\ge\sum_{i\in\{j,k\}}\frac{p_i}2\bigl(\log p_i+\log(1-q)\bigr)+q\log q-q .
\]
\end{lemma}

\begin{proof}
By Section~\ref{sec:entropy}, $-L(p)=\E_\pi\sum_ip_i\log p(\pi_{\ge i})$. Fix the ordering. The intervals $I_i=[p(\pi_{\ge i})-p_i,\,p(\pi_{\ge i})]$ partition $[0,1]$, and $p_i\log p(\pi_{\ge i})\ge\int_{I_i}\log y\,dy$. Summing over all $i$ gives $-L(p)\ge\int_0^1\log y\,dy=-1$. Summing over $i\notin\{j,k\}$ gives at least $\int_0^q\log y\,dy=q\log q-q$, because $\log$ is increasing and these intervals have total length $q$. For the other two indices, $p(\pi_{\ge j})\ge p_j$ always and $p(\pi_{\ge j})\ge p_j+p_k=1-q$ with probability $\frac12$, and similarly for $k$.
\end{proof}

\begin{proof}[Proof of Theorem~\ref{thm:structure}]
We may assume that $\varepsilon$ is small, since $\omega(\varepsilon)=\frac12$ is admissible otherwise. Let $\sigma$ have the Gibbs distribution of $A$, let $P=(p_{ij})$ be its marginal matrix with rows $p_i$, and set $E=\sum_i\Lambda(p_i)-H(\sigma)\ge0$. By \eqref{eq:LambdaL} and the identity $\log\per A=H(\sigma)+\sum p_{ij}\log a_{ij}$,
\begin{equation}\label{eq:exact}
 \log\frac{2^{n/2}\F(A)}{\per A}=\sum_{i=1}^n\Delta(p_i,a_i)+E .
\end{equation}
By assumption the left side is at most $\varepsilon n$, and hence so is each term on the right.

\emph{The graph of large entries.} Let $\tau=\varepsilon^{1/8}\le\frac1{10}$, and call row $i$ \emph{good} if $C\Delta(p_i,a_i)^{1/4}\le\tau$, with $C$ from Lemma~\ref{lem:close}. The number $b$ of other rows is at most $C^4\tau^{-4}\varepsilon n=C^4\varepsilon^{1/2}n$. For a good row $i$ let $T_i$ be the pair of columns provided by Lemma~\ref{lem:close}. Then $a_{ij}$ and $p_{ij}$ are within $\tau$ of $\frac12$ for $j\in T_i$. Let $\mathcal G$ be the bipartite graph that joins every good row $i$ to the two columns in $T_i$. Since $P$ is doubly stochastic and $3(\frac12-\tau)>1$, every column has degree at most two. So the components of $\mathcal G$ are paths, cycles and isolated columns. Let $c$ be the number of cycles.

\emph{An encoding of $\sigma$.} For a good row let $Y_i=\ast$ if $\sigma(i)\in T_i$ and $Y_i=\sigma(i)$ otherwise. For the other rows let $Y_i=\sigma(i)$. Given $Y=(Y_i)$, the rows with $Y_i=\ast$ and the set of columns they occupy are known, and $\sigma$ matches them perfectly within $\mathcal G$. A path has at most one perfect matching, and so has a cycle from which vertices have been removed, while a full cycle has two. Hence $H(\sigma\mid Y)\le c\log2$ and
\[
 H(\sigma)\le\sum_iH(Y_i)+c\log2 .
\]

\emph{The contribution of the rows.} For a good row let $q=1-\sum_{j\in T_i}p_{ij}\le\tau$ and $T_i=\{j,k\}$. Then $H(p_i)-H(Y_i)=(1-q)H_2(p_{ij}/(1-q))$, where $H_2$ is the binary entropy, and Lemma~\ref{lem:Llower} gives
\[
 \Lambda(p_i)-H(Y_i)=H(p_i)-H(Y_i)-L(p_i)\ge\tfrac12\log2-\omega_1(\tau),
\]
where $\omega_1(\tau)\to0$ as $\tau\to0$, uniformly in the number of columns: the lower bound depends only on $(p_{ij},p_{ik},q)$, is continuous, and equals $\log2-\frac12\log2$ at $(\frac12,\frac12,0)$. For the other rows $\Lambda(p_i)-H(Y_i)=-L(p_i)\ge-1$. Therefore
\[
 \varepsilon n\ge E\ge(n-b)\bigl(\tfrac12\log2-\omega_1(\tau)\bigr)-b-c\log2 ,
\]
and so $c\ge\frac n2-\omega_2(\varepsilon)n$ with $\omega_2(\varepsilon)\to0$.

\emph{Conclusion.} Every cycle of $\mathcal G$ contains at least two rows. If $c_2$ of them contain exactly two, then $2c_2+3(c-c_2)\le n$, so $c_2\ge3c-n\ge\frac n2-3\omega_2(\varepsilon)n$. In a cycle with two rows $i,i'$ we have $T_i=T_{i'}$, and the four entries of $A$ in these rows and columns are within $\tau$ of $\frac12$. Different cycles are disjoint. This proves the theorem with $\omega(\varepsilon)=\max\{3\omega_2(\varepsilon),\varepsilon^{1/8}\}$ for small $\varepsilon$.
\end{proof}

\begin{remark}
The term $E$ in \eqref{eq:exact} is needed. The $2n$-cycle with all weights $\frac12$ has $\Delta(p_i,a_i)=0$ for every row, but $\per A=2^{1-n}$ is much smaller than $2^{n/2}\F(A)=2^{-n/2}$.
\end{remark}

\section{Comparison with the Bethe permanent}\label{sec:kappa}

For probability vectors $p,a$ with $\supp p\subseteq\supp a$, let
\[
 V(p,a)=\sum_j\Bigl(p_j\log\frac{a_j}{p_j}+f(p_j)-f(a_j)\Bigr).
\]
Then $\beta(A,P)-\log\F(A)=\sum_iV(p_i,a_i)$, where $p_i,a_i$ are the rows of $P$ and $A$. Let
\[
 \zeta(x)=\log x-(1-x)\log(1-x)+(1-x),\qquad\log\kappa=\max_{0<x\le1}\zeta(x).
\]
The maximum is attained where $\log\frac1{1-x}=\frac1x$, that is, at $1-x=0.25924\ldots$, and $\log\kappa=0.30913\ldots$.

\begin{proposition}\label{prop:kappa}
$V(p,a)<\log\kappa$ for all $p$ and $a$.
\end{proposition}

\begin{proof}
Fix $a$, with all $a_j>0$, and let $p$ maximize $V(\cdot,a)$ over the simplex.

\emph{Case 1: $p$ is a point mass.} Let $p=e_1$ and $x=a_1$. By the power series, $-f(z)\le z$, strictly for $z>0$. Hence $V(p,a)=\log x-f(x)-\sum_{j\ge2}f(a_j)\le\zeta(x)\le\log\kappa$. The first inequality is strict if $x<1$, and for $x=1$ we have $V=0$.

\emph{Case 2: $p$ is not a point mass.} Then every $p_j$ lies in $(0,1)$, since moving mass $\varepsilon$ from a coordinate in $(0,1)$ to one with $p_j=0$ changes $V$ by $\varepsilon\log\frac1\varepsilon+O(\varepsilon)>0$ for small $\varepsilon$. The Lagrange condition says that $\log a_j-\log p_j-\log(1-p_j)$ is constant, so
\[
 a_j=\frac{p_j(1-p_j)}\nu,\qquad\nu=1-\sum_ip_i^2,\qquad V(p,a)=-\log\nu+\sum_j\log(1-p_j)-\sum_jf(a_j).
\]
Let $p_1=r$ be the largest coordinate, $x=a_1$ and $\tau=\sum_{j\ge2}p_j^2=1-r^2-\nu$. We have $\log\nu=\log r+\log(1-r)-\log x$, $\log(1-p_j)\le-p_j-\frac12p_j^2$, and $-f(a_j)\le a_j$ for $j\ge2$. Therefore
\begin{equation}\label{eq:Gxr}
 V(p,a)\le\zeta(x)+r-1-\log r-\frac\tau2,\qquad\tau=1-r^2-\frac{r(1-r)}x .
\end{equation}
Since $\nu\le1-r^2$, we have $x\ge\frac r{1+r}$. Since $\tau\le r(1-r)$, we have $\nu\ge1-r$ and $x\le r$. Since $\tau\le(1-r)^2$, we have $\nu\ge2r(1-r)$ and $x\le\frac12$. For fixed $r$, the right side of \eqref{eq:Gxr} has $x$-derivative
\[
 \frac1x+\log(1-x)-\frac{r(1-r)}{2x^2}\ge\frac1x+\log(1-x)-\frac{1-r^2}{2x}\ge\frac1{2x}+\log(1-x)>0,
\]
where we used $r\le(1+r)x$ and then $x\le\frac12$. So we may replace $x$ by its upper bound.

If $r\le\frac12$, put $x=r$. The bound becomes $-(1-r)\log(1-r)-\frac12r(1-r)$. Its derivative $\frac12+r+\log(1-r)$ is at least $1-\log2>0$ on $[0,\frac12]$, because it is concave in $r$ and equals $\frac12$ and $1-\log2$ at the endpoints. So the bound is at most its value $\frac12\log2-\frac18<0.222$ at $r=\frac12$. If $r\ge\frac12$, put $x=\frac12$. The bound becomes $\zeta(\frac12)+r-1-\log r-\frac12(1-r)^2$, whose derivative $(1-r)(1-\frac1r)$ is nonpositive. So it is again at most $\frac12\log2-\frac18$. Finally $\log\kappa\ge\zeta(\frac34)>0.308$.
\end{proof}

\begin{proof}[Proof of Theorem~\ref{thm:kappa}]
If $\Be(A)=0$ there is nothing to prove. Otherwise apply Proposition~\ref{prop:kappa} to every row of a maximizing $P$. For optimality let $0<u<1$ and
\[
 A_n=(1-u)I+\frac u{n-1}(J_n-I),
\]
which is doubly stochastic. Taking $P=I$ gives
\[
 \frac1n\log\frac{\Be(A_n)}{\F(A_n)}\ge\log(1-u)-u\log u-(n-1)f\Bigl(\frac u{n-1}\Bigr)\longrightarrow\log(1-u)-u\log u+u
\]
as $n\to\infty$. Now choose $u$ to maximize the limit.
\end{proof}

\section{Further consequences}\label{sec:further}

\subsection{Hafnians}
For a symmetric $N\times N$ matrix $A$ with $N$ even, let $\haf A=\sum_M\prod_{\{i,j\}\in M}a_{ij}$, where $M$ runs over the perfect matchings of the complete graph on $[N]$.

\begin{corollary}\label{cor:haf}
Let $N$ be even and let $A$ be a symmetric nonnegative $N\times N$ matrix with zero diagonal and unit row sums. With $m_i=\max_ja_{ij}$ and $\rho$ as in \eqref{eq:rho},
\begin{equation}\label{eq:haf}
 \haf A\le\prod_{i=1}^N\rho(m_i)^{1/2}\prod_{1\le i<j\le N}(1-a_{ij})^{1-a_{ij}}\le2^{N/4}\prod_{1\le i<j\le N}(1-a_{ij})^{1-a_{ij}} .
\end{equation}
The first and the last expression are equal if and only if the weighted graph of $A$ is a disjoint union of $4$-cycles with all edge weights $\frac12$.
\end{corollary}

\begin{proof}
It is well known that $(\haf A)^2\le\per A$; this is how Alon and Friedland \cite{AlonFriedland} derive their bound for the number of perfect matchings from the Br\'egman--Minc inequality. Indeed, the union of an ordered pair $(M_1,M_2)$ of perfect matchings consists of common edges and of even cycles of length at least four. Common edges correspond to transpositions, and the two ways to distribute the edges of a longer cycle between $M_1$ and $M_2$ correspond to its two orientations. This gives a weight-preserving bijection between the pairs and the permutations all of whose cycles are even. Now \eqref{eq:haf} follows from Theorem~\ref{thm:bounded}, since $\F(A)=\prod_{i<j}(1-a_{ij})^{2(1-a_{ij})}$ and $\rho\le\sqrt2$.

If the first and the last expression agree, then $A$ attains equality in \eqref{eq:main}. So the indices split into pairs $\{i,i'\}$ such that the rows $i,i'$ have the same support $\{j,j'\}$, with entries $\frac12$. As the diagonal vanishes, $\{i,i'\}\cap\{j,j'\}=\emptyset$. By symmetry $i$ and $i'$ belong to the supports of the rows $j$ and $j'$, which have size two. So $\{i,i',j,j'\}$ spans a component that is a $4$-cycle. Conversely, a $4$-cycle with weights $\frac12$ has hafnian $\frac12=2\cdot(\frac12)^{4\cdot\frac12}$, and both expressions are multiplicative over components.
\end{proof}

The bound with $2^{N/4}$ is independent of \cite{Sra}. There is no lower bound of the form $\haf A\ge c^N\prod_{i<j}(1-a_{ij})^{1-a_{ij}}$ with $c>0$, because $\haf A=0$ for two disjoint triangles with weights $\frac12$. For lower bounds under expansion conditions see \cite{RSZ}.

\subsection{Support graphs of large girth}\label{sec:girth}

Combining Theorem~\ref{thm:row} with an entropy inequality of Dong and Jain \cite{DJ} gives a bound that interpolates between $\F$ and $\Be$.

\begin{theorem}\label{thm:girth}
Let $A$ be a doubly stochastic $n\times n$ matrix whose bipartite support graph has girth at least $g$, where $g\ge4$ is even. Then
\begin{equation}\label{eq:girth}
 \per A\le2^{2n/g}\,\Be(A)^{1-4/g}\,\F(A)^{4/g},
\end{equation}
with equality for disjoint unions of $g$-cycles with all weights $\frac12$.
\end{theorem}

For $g=4$ this is Theorem~\ref{thm:main} for doubly stochastic matrices. In general it improves the bound $2^{2n/g}\Be(A)$ of \cite[Theorem 1.3]{DJ} by the factor $(\F(A)/\Be(A))^{4/g}\le1$.

Let $G$ be a bipartite graph with $n$ vertices on each side and girth at least $g$. Let $\mu$ be a probability distribution on its perfect matchings, with edge marginals $P=(p_{ij})$. For a vertex $v$, let $p_v$ be the corresponding row or column of $P$, and set $\Xi(p)=\Hc(p)-L(p)$. By \eqref{eq:LambdaL}, $\Xi$ is the functional denoted by $F$ in \cite[Definition 2.8]{DJ}. Dong and Jain \cite[Theorem 3.1]{DJ} proved
\begin{equation}\label{eq:DJ}
 H(\mu)\le\sum_{i,j}\bigl(-p_{ij}\log p_{ij}+f(p_{ij})\bigr)+\frac2g\sum_v\Xi(p_v),
\end{equation}
where $v$ ranges over all $2n$ vertices.

\begin{proof}[Proof of Theorem~\ref{thm:girth}]
By \eqref{eq:chain}, $\per A\ge\F(A)>0$. Let $\mu$ be the Gibbs distribution of $A$ and $P$ its marginal matrix. By \eqref{eq:DJ},
\[
 \log\per A\le\beta(A,P)+\frac2g\sum_v\Xi(p_v).
\]
Let $a_v$ be the row or column of $A$ at $v$, which is a probability vector because $A$ is doubly stochastic. Theorem~\ref{thm:row} gives $\Xi(p_v)\le\frac12\log2+\Hc(p_v)-\Hc(a_v)+\D{p_v}{a_v}$. Every entry belongs to one row and one column, so summation yields
\[
 \frac12\sum_v\Xi(p_v)\le\frac n2\log2+\log\F(A)-\beta(A,P).
\]
Hence
\[
 \log\per A\le\Bigl(1-\frac4g\Bigr)\beta(A,P)+\frac{2n}g\log2+\frac4g\log\F(A),
\]
and $\beta(A,P)\le\log\Be(A)$ completes the proof. If $A$ is a disjoint union of $2n/g$ cycles of length $g$ with weights $\frac12$, then $\per A=2^{2n/g-n}$. For every $P$ supported on such a cycle with alternating weights $\rho,1-\rho$, the terms of $\beta$ add up to $-\frac g2\log2$. Thus $\Be(A)=\F(A)=2^{-n}$, and equality holds in \eqref{eq:girth}.
\end{proof}

\begin{example}
Let $C$ be the permutation matrix of a $3$-cycle and $A=0.6\,I+0.4\,C$. The support graph is a $6$-cycle, and $\per A=0.6^3+0.4^3=0.28$. Here $\Be(A)=0.6^3$ and $\F(A)=(0.6^{0.6}\,0.4^{0.4})^3$. The bound of \cite{DJ} with $g=6$ is $0.4320$, Theorem~\ref{thm:main} gives $0.3756$, and Theorem~\ref{thm:girth} gives $0.3123$. The expression $2^{2n/g}\F(A)=0.2656$ is smaller than $\per A$, so the factor $\Be(A)^{1-4/g}$ in \eqref{eq:girth} cannot be replaced by $\F(A)^{1-4/g}$.
\end{example}

\section{Open problems}\label{sec:open}

\begin{enumerate}[label=\textbf{\arabic*.},leftmargin=*,itemsep=6pt]
\item \textbf{Maxima between $\frac13$ and $\frac12$.} Numerically, the formula in the first line of \eqref{eq:rho} seems to give a valid bound $\Rr(a)\le\rho(m)\prod_j(1-a_j)^{1-a_j}$ for all $m=\max_ja_j\le\frac12$. Our proof stops slightly above $m=\frac13$, where the inequality $(1-\vartheta(m))\gamma'(m)\ge-w'(m)$ fails. Is the formula valid up to $\frac12$? This would unify Theorems~\ref{thm:row} and~\ref{thm:bounded} for rows without entries above $\frac12$.

\item \textbf{A direct proof.} Theorem~\ref{thm:orlicz} follows in a few lines from a recursion for $\Lambda$ and a sharp inequality on the simplex. Is there a similar proof of Theorem~\ref{thm:row}, without the distinction between rows with and without a large entry?

\item \textbf{Odd dimensions.} Let $C_n=\sup\per A/\F(A)$ over row-stochastic $n\times n$ matrices. Then $C_n=2^{n/2}$ for even $n$, but for odd $n\ge3$ the value is unknown. Numerical optimization suggests $C_3\approx2.696<2^{3/2}$, attained at a matrix $xI+\frac{1-x}2(J_3-I)$ with $x\approx0.67$, and not at $\frac12J_2\oplus1$ or $\frac13J_3$.

\item \textbf{Rates in the structure theorem.} The proof of Theorem~\ref{thm:structure} gives an explicit but weak function $\omega$. What is the correct order? The blocks after \eqref{eq:stab} show that $\omega(\varepsilon)$ cannot be smaller than a constant times $\varepsilon^{1/4}$. Is there an analogous structure theorem for near-equality in Theorem~\ref{thm:bounded} with $k\ge3$?

\item \textbf{The best row factor.} Among all functions $\mathcal N$ on nonnegative vectors, symmetric and unchanged by adding zero coordinates, for which $\per A\le\prod_i\mathcal N(a_i)$ holds in every dimension, is $\Rr$ minimal at vectors that are not uniform on their support? It is minimal at uniform vectors, by $J_k$.

\item \textbf{Mixed discriminants.} Gurvits's lower bound extends to mixed discriminants and to coefficients of stable polynomials, and \cite[Remark 1.4]{GS14} suggests looking for upper bounds in that generality. We do not know a noncommutative analogue of Theorem~\ref{thm:row}.
\end{enumerate}

\appendix
\section{Numerical constants}\label{app:const}

All decimal constants are exact rational numbers. The proofs use finitely many strict inequalities between them and values of logarithms at rational points, and in Section~\ref{sec:bounded} also Euler's constant. The logarithms can be certified in rational arithmetic by
\[
 \Bigl|\log y-2\sum_{k=0}^{N-1}\frac{\zeta^{2k+1}}{2k+1}\Bigr|\le\frac{2|\zeta|^{2N+1}}{(2N+1)(1-\zeta^2)},\qquad\zeta=\frac{y-1}{y+1},\quad y>0 ,
\]
and fractional powers are removed by cubing. Table~\ref{tab:const} lists the inequalities outside Table~\ref{tab:mono}. The ancillary file \texttt{verify\_constants.py} checks all of them with 40-digit interval arithmetic. It also checks symbolically the moments and coefficients in Lemma~\ref{lem:moment} and the formula for $J'''$. All margins exceed $10^{-5}$.

\begin{table}[ht]
\centering
\small
\begin{tabular}{@{}llll@{}}
\toprule
Used in & Quantity & Value & Required\\
\midrule
Lemma~\ref{lem:Bj} & $\frac{1+z}{12}+\frac{3z^2}{80}$ at $z=0.595$ & $0.14619\ldots$ & $>0.146>\frac2{15}$\\
Lemma~\ref{lem:scalar} & log of the ratio at $x=0.405$ & $-0.001149\ldots$ & $<-0.0011$\\
Lemma~\ref{lem:envelope} & $\Phi(\frac12)$ & $0.63451\ldots$ & $<0.66$\\
 & $\Phi(1)$ & $0.33212\ldots$ & $<0.335$\\
 & upper bound for $\Phi''$ on $[0,\frac12]$ & $0.28207\ldots$ & $<0.44$\\
Lemma~\ref{lem:monox} & $e_0(0.7)$ & $0.02408\ldots$ & $>0.024$\\
 & $e_1(0.7)$ & $0.12618\ldots$ & $>0.12$\\
Before \eqref{eq:smalls} & $0.65(1-\frac u2)-(1-u)^2-0.66u^2$ at $u=0.3$ & $0.0031$ & $>0$\\
 & the same at $u=0.6$ & $0.0574$ & $>0$\\
Lemma~\ref{lem:final} & $\chi(0.3)$ & $0.68957\ldots$ & $<0.690$\\
 & $\chi(0.595)$ & $0.78697\ldots$ & $<0.788$\\
 & $R_1(0.3)$ and $R_2(0.3)$ & $0.60220\ldots,\ 0.59132\ldots$ & $>0.602,\ <0.592$\\
 & $R_1(0.6)$ and $R_2(0.6)$ & $0.74437\ldots,\ 0.73793\ldots$ & $>0.744,\ <0.738$\\
Prop.~\ref{prop:bounded} & $\gamma(\frac13)+1$ & $0.49864\ldots$ & $<0.4987$\\
 & $1-e^{-0.4987}$ & $0.39268\ldots$ & $<0.393$\\
 & $\frac12+\frac s3-\frac{0.3412}{1-s}$ at $s=0.393$ & $0.06889\ldots$ & $>0$\\
 & $3\vartheta(\frac13)(1-\vartheta(\frac13))$ & $0.67428\ldots$ & $>0.674$\\
 & $-w'(\frac13)$ & $0.64918\ldots$ & $<0.6492$\\
Prop.~\ref{prop:kappa} & $\zeta(\frac34)$ & $0.30889\ldots$ & $>0.308$\\
\bottomrule
\end{tabular}
\medskip
\caption{Numerical inequalities used in the proofs. Decimals are truncated.}
\label{tab:const}
\end{table}

\section*{Statement on the use of AI}
\noindent
The author formulated the approach and used ChatGPT to assist with developing proofs and refining the exposition. Claude was used for proof reading and prepare the manuscript. The author takes full responsibility for the content of this paper.

%\section*{Acknowledgments}

\end{document}